%% file: main.tex
\documentclass[11pt]{amsart}
\usepackage{graphicx} 
\usepackage{amssymb} 
\usepackage{amsmath} 
\usepackage[a4paper, margin=1in]{geometry} 

\input{macros-zhiyu} 

\title[Gelfand Hecke algebras]{Gelfand Hecke algebras: rigidity, classification and generalized Satake isomorphism}
\author{Zhiyu Zhang}
\date{\today}

\begin{document}

\maketitle

\begin{abstract}
For a reductive group $G$ over $\mathbb Q_p$, we study compact open subgroups of $G(\mathbb Q_p)$ whose Hecke algebra is commutative. We establish basic results such as rigidity and finiteness up to conjugacy, under suitable assumptions. We give a full classification for split almost simple $G$ $(p \geq 5)$ using Moy--Prasad type filtrations, flag transitive Gelfand subgroups and abelianization of good compact opens. We also give a full classification of subgroups containing an Iwahori. We find examples from elliptic torus, good compact opens, central isogenies, small primes and an exceptional level for $\mathrm{PGL}_2(\mathbb Q_p)$. Finally, we prove generalized Satake isomorphisms, and give examples involving supercuspidal representations.
\end{abstract}

\tableofcontents

\section{Introduction}

Let $G$ be a reductive group over $\mathbb Q_p$. A compact open subgroup $K \leq G$ gives a Hecke algebra 
$$\mathcal{H}_K=C_c^\infty(K \backslash G(\mathbb Q_p) / K).$$
We call $K$ a Gelfand level if $\mathcal{H}_K$ is commutative. 

A natural problem is to classify all $K$ and compute $\mathcal{H}_K$ as a commutative algebra. In fact there are examples beyond hyperspecials and special parahorics. Another natural problem is to classify irreducible representations of $G$ with $K$-fixed vectors. The goal of this paper is to study Gelfand Hecke algebras and these questions in general. 

We state our main results. Firstly, deep Gelfand levels are related to spherical $G$-varieties with compact stabilizers.

\begin{theoremA}[finiteness]
The following are equivalent.
\begin{enumerate}
    \item There are only finitely many Gelfand levels up to $G(\mathbb Q_p)$-conjugacy.
    \item If $H$ is a closed compact Gelfand subgroup of $G$, then $H$ is open.
\end{enumerate}
\end{theoremA}

If $K$ is Gelfand, we show that $K$ is contained in a unique maximal compact open subgroup $J$. Moreover, $J$ is good by \cite{bruhat1972groupes}. Moreover, if $B$ is a minimal parabolic of $G$, we always have $G=BK$. Let $N$ be a normal compact open subgroup of $J$ with $D=J/N$, then we write 
$$
\mathrm{red}_{D}(K) = \mathrm{Im} ( K  \to D).
$$
We say that a Gelfand level $K$ is normal if $K$ is normal in $J$. We show that this is equivalent to $[J,J] \subseteq K \subseteq J$. In many cases, we find the Gelfand subgroup $\mathrm{red}_{D}(K) \leq D$ and its action on $M_1=Im ( N \cap K \to  N / \Phi(N))$ (the Frattini quotient of $N$) can be used to recover $K$. 

\begin{theoremB}[split rigidity]
Let $G$ be a split almost simple group over $\mathbb Q_p$, where $p \geq 5$.  Consider the simply connected cover
\[
\rho:G^{sc} \to G.
\]
We have $\rho(G^{sc}(\mathbb Z_p)) = [G(\mathbb Z_p), G(\mathbb Z_p)]$ for all hyperspecial $J=G(\mathbb Z_p)$.
\begin{enumerate}
    \item $G \not = \mathrm{SL}_2, \mathrm{SO}_{2n+1}$. Then $K$ is Gelfand iff $[J,J] \subseteq K$ for some hyperspecial $J=G(\mathbb Z_p)$.
    \item $G=\mathrm{SO}_{2n+1}, n \geq 3$. Then $K$ is Gelfand iff $[J,J] \subseteq K \subseteq J$and $G=BK$. There are $5$ Gelfand levels up to conjugacy, matching $5$ subgroups of $\mathbb Q_p^\times / (\mathbb Q_p^\times)^2 $ via spinor norm.
\end{enumerate} 
\end{theoremB}

To show these $K$ are Gelfand, we may apply Gelfand trick using a Chevalley involution on $G$.

\begin{theoremC}[exotic split examples in rank $1, 2$]

If $G=\mathrm{PGL}_2(\mathbb Q_p)$, $K \subseteq J$ is Gelfand iff  
\begin{itemize}
    \item $J$ is hyperspecial and $[J,J] \subseteq K$.
     \item or $J$ is hyperspecial and $K=K_{ex}$ determined by the condition $\Ker(PGL_2(\mathbb Z_p) \to \PGL_2(\mathbb Z/p^2)) \subseteq K_{ex}$ and $K_{ex} \mod p = N_0$ is the normalizer of a non-split Cartan and $K_{ex} \mod p^2 = V \rtimes N_0$ where $V \subseteq Lie G$ is $N_0$-stable and $\dim V=2$.
    \item or $J$ is hyperspecial and $K=\mathrm{red}^{-1}(H)$ where $H=A_4 (p=5)$, $H=S_4 (p=5,7,11)$, $H=A_5 (p=11,19,29)$.
    \item or $T \subseteq K$ for an elliptic torus $T \leq G$.
\end{itemize}

If $G=\mathrm{SL}_2(\mathbb Q_p)$, $K$ is Gelfand iff 
\begin{itemize}
    \item $K=J$.
    \item or $K=\mathrm{red}^{-1}(H)$ where $H=2.A_4 (p=5)$, $H=2.S_4 (p=7)$, $H=2.A_5 (p=11,19,29)$.
\end{itemize}

If $G=\mathrm{SO}_5(\mathbb Q_p)$ and $p \geq 5$, $K \subseteq J$ is Gelfand iff
\begin{itemize}
    \item $J$ hyperspecial, $[J, J] \subseteq K \subseteq J$.
    \item  or $J$ good non-special, $[J,J] \subseteq K \subseteq J$ and $G=BK$.
    \item or $J$ good  non-special, $K=\mathrm{red}^{-1}(H)$ where $H \leq O_4(\mathbb F_p)$ is a Gelfand and flag transitive subgroup given by $H = \pm (A_4 \times A_4) \rtimes C_2  (p=5)$, $H = \pm (S_4 \times_{C_2} S_4) \rtimes C_2 (p=5)$, $H= \pm I (S_4 \times S_4) \rtimes C_2 (p=7), H = \pm  (A_5 \times A_5) \rtimes C_2 (p=11,19,29)$.
\end{itemize}

\end{theoremC}

To prove these examples are Gelfand, we use that if $KgK=Kg^{-1}K$ for all $g \in G(\mathbb Q_p)$, then $K$ is Gelfand. For $G=\mathrm{SO}_5$ and non-special $J$, we use natural projection $p:O_4(\mathbb F_p) \to PO_4(\mathbb F_p)$ and the exceptional isomorphisms $PO_4(\mathbb F_p) = PSO_4(\mathbb F_p) \rtimes C_2$ and
$$
PSO_4(\mathbb F_p)=\mathrm{PGL}_2(\mathbb F_p) \times_{C_2} \mathrm {PGL}_2(\mathbb F_p).
$$

In general, we have similar examples and classify Gelfand levels containing an Iwahori.

\begin{theoremD}[Iwahori classification] \label{thm: Iwahori classification}
Let $G$ be a reductive group over a local field $F$. Then a compact open subgroup $K$ containing Iwahori $I$ is Gelfand,  iff the index set $R \subseteq \widetilde{W}$ of Iwahori double cosets in $K$ has full projection to $W_0$, i.e. 
\[
\mathrm{pr}(R)=W_0.
\]
In particular, if $G$ is simply connected then $K$ must be a special parahoric.
\end{theoremD}

Hence the stabilizers of a $\pi$-modular lattice in ramified unitary groups and an almost $\pi$-modular lattice in split orthogonal groups are Gelfand, which is useful for the arithmetic inner product formula on unitary groups \cite{chi2026spherical} and orthogonal groups involving ramified primes. 

Finally, we establish the generalized Satake isomorphisms, see Section $\S 6$.

\subsection*{Further work and questions}

For general $G$, we propose some questions:
\begin{enumerate}
    \item Without applying a classification of irreducible representations, how to show these exceptional $K \leq G(\mathbb Q_p)$ (resp. exceptional $H \leq G(\mathbb F_p)$) are indeed Gelfand? 
    \item If $K$ is Gelfand, then $G=BK, KaKbK=KbKaK, \forall a,b \in G$.  How about the converse?
    \item For a Gelfand $K$, how to classify double $K$-cosets?
    \item For any $K$,  what is the map $K^{ab} \to G(\mathbb Q_p)^{ab}$? What are possible values of $\dim \pi^K$? 
    \item For normal $K_1 \trianglelefteq K_0$, what is $\pi^{K_1} \in \mathrm{Rep} (K_0/K_1)$? When is it irreducible?
\end{enumerate}

If we understand all irreducible representations of $G(\mathbb Q_p)$, we can classify all Gelfand levels using representation theory. Conversely, studying Gelfand levels helps us study representations of $G(\mathbb Q_p)$, such as a local theory of newforms, test functions in trace formulas and representations with $K$-fixed vectors where $K$ is a congruence subgroup. In \cite[\S 4]{gross2022simple}, the Frattini quotient of a pro-p Sylow subgroup $P$ of $\mathrm{SL}_2(\mathbb Z_p)$ is computed as $P^{ab}=\mathbb F_p^2$, which motivates the discovery of simple supercuspidals. Our computation may also discover some interesting representations.

In a forthcoming work, we will further study Gelfand levels and deduce some arithmetic applications. We will handle quasi-split cases and give more examples. Guided by geometric Satake for ramified groups and exotic good reductions of Shimura varieties, we can consider geometric Satake, affine Deligne--Lusztig varieties and local models of Shimura varieties for some Gelfand levels. Moreover, we may formulate arithmetic intersection conjectures on Shimura varieties and Rapoport--Zink spaces using these Gelfand levels.

\subsection*{Acknowledgment} This project began in 2025, motivated by categorical local Langlands and chains of compact open subgroups. We thank Xinwen Zhu for useful discussions on central isogeny and Langlands correspondence. We also thank Shenghao Li for useful discussions on Bernstein center. The author used a large language model to compute Gelfand and flag transitive examples in finite groups of Lie type for prime $p \leq 59$.

\section{Flag transitivity, rigidity and finiteness}

Let $G$ be a reductive group over $\mathbb Q_p$. Let $B=MU$ be a minimal parabolic of $G$.

\begin{proposition}
If a compact open subgroup $K$ is a Gelfand level, then $G=BK$. Moreover, $K$ is Gelfand iff for any irreducible representation $\pi$ of $G(\mathbb Q_p)$, $\dim \pi^K \leq 1$.
\end{proposition}
\begin{proof}
By considering generic irreducible principal series, we find that $K$ acts transitively on $G/B$, hence $G=BK$.
\end{proof}

\begin{proposition}
Let $K$ be a Gelfand level. Then there is a unique maximal compact open subgroup $J$ containing $K$. Moreover, $J$ is a good maximal compact open subgroup.
\end{proposition}
\begin{proof}
The existence is clear. Let $J_1, J_2$ be two compact open subgroups containing $K$. By commutativity of $\mathcal{H}_K$, we have $J_1J_2=J_2J_1$ is also a compact open subgroup containing $K$. This shows the uniqueness. Since $G=BK$, we have $G=BJ$ so $J$ is good.
\end{proof}

\begin{theorem}[Flag Transitivity and Gelfand mod $p$] \label{thm: flag transitive + Gelfand mod p}
Let $K$ be a Gelfand level. Assume that there is a finite group $D$ and a surjective map $J \to D$. Let $\mathrm{red}_D{K}=Im(K \to D)$. Then 
\begin{enumerate}
    \item $\mathrm{red}_D{K}\leq D $ is a Gelfand subgroup.
    \item for any parabolic $P$ of $G$, $\mathrm{red}_D{K}$ acts transitively on $D/\mathrm{red}(P \cap J)$.
\end{enumerate} 
\end{theorem}
\begin{proof}
The first claim follows from the embedding $\mathbb{C}[\mathrm{red}_D K \backslash D / \mathrm{red}_D{K} ] \hookrightarrow \mathcal{H}_K$. As $G=PK$, we get $J=(P \cap J)K$, which implies $D= (\mathrm{red}{P \cap J}) \mathrm{red}{K}$.
\end{proof}

\begin{remark}
Later, we will use the action of $\mathrm{red}(K)$ on the Frattini quotient of $\Ker(J \to D)$ to prove that $K$ contains $\Ker(J \to D)$ in many cases.     
\end{remark}

\begin{proposition} \label{prop: hyperspecial implies Gelfand}
Let $p \geq 5$. Assume $K \subseteq J$ and $J$ is hyperspecial in a split reductive group $G$. Assume that $J_1=\Ker(J \to D=J(\mathbb F_p)) \subseteq K$. Let $\mathrm{red}(K) \leq J(\mathbb F_p)$. We assume that $G$ is almost simple, if the rank of $G$ is at least $2$.

Then $K$ is Gelfand iff $\mathrm{red}(K)$ is a flag transitive and Gelfand subgroup of $D$.
\end{proposition}
\begin{proof}
One direction is proved by above Theorem.

To prove another direction, we note that if $\mathrm{red}(K)$ is flag transitive, $J_1 \subseteq K$ implies $G=BK$. So $\dim \pi^K \leq 1$ for any principal series $\pi$. 

Assume $G$ has semi-simple rank $1$. If $\pi$ is a subquotient of a (irreducible or reducible) principal series, then $G=BK$ implies $\dim \pi^K \leq 1$. If $\pi$ is not a subquotient of a principal series, then $\pi$ must be a supercuspidal. But if $\pi$ is an irreducible representation with $K$-fixed vector, we have $\pi^{J_1} \not =0$. Then by classification of depth zero supercuspidal \cite[Proposition 6.8]{moy1996jacquet}, $\pi$ is induced from an irreducible cuspidal representation of $D$. As $\mathrm{red}(K)$ is Gelfand, $\dim \pi^K = \dim (\pi^{J_1})^{\mathrm{red}(K)} \leq 1$. Hence $K$ is Gelfand.

Assume $G$ has semi-simple rank at least $2$, then we apply Theorem \ref{hyperspecial rigidity rank at least 2}.

\end{proof}

\begin{definition}[Gelfand rigidity]
A Gelfand level $K \subseteq J$ is called normal if $K \trianglelefteq J$. We say that $G$ has Gelfand rigidity if every Gelfand level is normal. 
\end{definition}

\begin{definition}[Weak Gelfand rigidity]
Let $R_J$ be the maximal normal pro-$p$ subgroup of $J$. A Gelfand level $K \subseteq J$ is of $J$-level zero if 
$$
R_J \subseteq K.
$$
We say that $G$ has weak Gelfand rigidity if every Gelfand level $K$ is of $J$-level zero for $K \subseteq J$. 
\end{definition}

\begin{lemma}
A Gelfand level $K$ is normal iff $[J, J] \subseteq K \subseteq J$.
\end{lemma}
\begin{proof}
If $K$ is normal, then the algebra $\mathbb C[J/K]$ is a subalgebra of $\mathcal{H}_K$. So $\mathbb C[J/K]$ is commutative, which implies that $[J,J] \subseteq K$. 
\end{proof}

\begin{remark}
This lemma can be generalized to show that if there is a normal subgroup $K' \trianglelefteq K$, then $K/K'$ must be abelian if $K'$ is Gelfand.
\end{remark}

\begin{proposition}
If $G$ is semi-simple and has Gelfand rigidity, then there are only finitely many Gelfand levels up to $G(\mathbb Q_p)$-conjugacy.  
\end{proposition}
\begin{proof}
As $G$ is semi-simple, $[J,J]$ is open. Thus, there are only finitely many $K$ between $[J, J]$ and $J$. As there are only finitely many $J$ up to $G(\mathbb Q_p)$-conjugacy, we get finiteness.
\end{proof}

\begin{definition}
The set of compact Gelfand subgroups is
\[
\Omega(G)=\{  H \leq G | H \, \text{compact Gelfand subgroup} \}
.
\]
The set of compact open Gelfand subgroups is
\[
\Omega^{open}(G)= \{ K \leq G | K \, \text{compact open Gelfand subgroup} \} .
\]

\end{definition}

\begin{example}
Let $T=E^\times / \mathbb Q_p^\times \leq G=\mathrm{PGL_2}(\mathbb Q_p)$ for a quadratic field extension $E$ of $\mathbb Q_p$. Then $T \in \Omega(G) - \Omega^{open}(G)$.
\end{example}

\begin{proposition}
If compact $H_1 \subseteq H_2$ and $H_1 \in \Omega(G)$, then $H_2 \in \Omega(G)$.
\end{proposition}
\begin{proof}
This follows from $\pi^{H_2} \subseteq \pi^{H_1}$  .  
\end{proof}

\begin{theorem}[Theorem A]
The following are equivalent.
\begin{enumerate}
    \item There are only finitely many Gelfand levels up to $G(\mathbb Q_p)$-conjugacy.
    \item If $H$ is a closed compact Gelfand subgroup of $G$, then $H$ is open.
\end{enumerate}
\end{theorem}
\begin{proof}
$(1) \implies (2)$: assume that there is a compact closed Gelfand subgroup $H \leq G$ with $\dim H < \dim G$. Choose $H \subseteq J$ where $J$ is a maximal compact open subgroup.

Then choose a decreasing chain of normal open subgroups $K_m \subseteq J$ with $\bigcap_m K_m = \{ 1 \}$. As $K_m$ is normal,  $HK_m=K_mH$ is a subgroup. Then $HK_m \in \Omega(G)$ for any $m$ and their volumes take infinitely many values. Therefore, there are infinitely many conjugacy classes of Gelfand levels. 

$(2) \implies (1)$: we note that $\Omega(G)$ is closed under taking limits. Assume that $(1)$ is not true. Then we can take a maximal compact open subgroup $J$ with infinitely many distinct Gelfand $K_m \leq J$ and $\lim_m K_m =K$ exists. By $(2)$, $K$ must be compact open. Then we must have $K_m=K$ for large enough $m$ by Frattini's argument. Contradiction! 
\end{proof}

For a good maximal compact open subgroup $J \subseteq G$, let 
\[
\Omega(G, J)= \{ H \in \Omega(G) | H \leq J  \} .
\]

\begin{proposition}
Let $H$ be a compact Gelfand subgroup of $G$. Then $H$ is contained in a unique maximal compact open subgroup $J$ of $G$. Moreover, $J$ is good.
\end{proposition}
\begin{proof}
We have $G=BH$, so $H$ acts transitively on $G/B$. For any maximal compact open subgroup $J$ containing $H$, we get $G=BJ$ so $J$ is good. If $H \subseteq J_1 \cap J_2$, then $J_1 \cap J_2$ is Gelfand but contained in two maximal compact open subgroups, so we must have $J_1=J_2$.
\end{proof}

For any compact open subgroup $K$, we denote by $E_K=\Ker(K^{ab} \to G^{ab})$. A $1$-dimensional character of $K$ extends to $G(\mathbb Q_p)$ iff it is trivial on $E_K$. For any $K$, the pro-$p$ radical of $K$ is the maximal normal pro-$p$ closed subgroup of $K$.

\begin{proposition}
If $H \leq G$ is compact Gelfand, $Z \leq Z(G)$, then $HZ/Z$ is compact Gelfand in $G/Z$.
\end{proposition}
\begin{proof}
This follows from the definition.
\end{proof}

\begin{theorem}[Gelfand and inverse]
If $KgK=Kg^{-1}K$ for every $g \in G(\mathbb Q_p)$, then $K$ is Gelfand.

If every irreducible representation $\pi$ of $G(\mathbb Q_p)$ is self-dual, then $K$ is Gelfand iff $KgK=Kg^{-1}K$ for every $g \in G(\mathbb Q_p)$. In particular, this holds for split $G=\mathrm{SO}_{2n+1}(\mathbb Q_p)$.
\end{theorem}
\begin{proof}
If $KgK=Kg^{-1}K$ for every $g \in G(\mathbb Q_p)$, then we can apply the standard Gelfand trick.

For another direction, by definition we have $\mathrm{Tr}(\pi^\vee)(f)=\mathrm{Tr}(\pi)(\widetilde{f})$ where $\widetilde{f}(g):=f(g^{-1})$. Assume $K$ is Gelfand and every $\pi$ is self-dual, then we have $\mathrm{Tr}(\pi)(f)=\mathrm{Tr}(\pi)(\widetilde{f})$ for any $f \in \mathcal{H}_K$. But $\mathcal{H}_K$ is commutative so either $\pi^K =0 $ or $\dim \pi^K=1$. This shows $f \in \mathcal{H}_K$ is determined by $\mathrm{Tr}(\pi)(f)$ for all $\pi$. This shows that $f=\widetilde{f}$. Take $f=1_{KgK}$, $\widetilde{f}=1_{Kg^{-1}K}$. We find $KgK=Kg^{-1}K$.

Using outer conjugacy by $\mathrm{O}_{2n+1}(\mathbb Q_p)$, we see that every irreducible representation of $G=\mathrm{SO}_{2n+1}(\mathbb Q_p)$ is self-dual.
\end{proof}

In other words, for all exceptional $K \leq \mathrm{SO}_{2n+1}(\mathbb Q_p)$, we may use direct computation to show $KgK=Kg^{-1}K$ hence $K$ is indeed Gelfand.

\begin{remark}
Similarly, for a finite group $D$ of Lie type, a subgroup $H \leq D$ satisfies $HgH=Hg^{-1}H$ for all $g \in D$ iff $H$ is Gelfand and every irreducible representation of $D$ with non-zero $H$-fixed vector is self-dual. In particular, this applies for $D=O_{2n}(\mathbb F_p), p \geq 5$.
\end{remark}

\section{Split classification in hyperspecials}

In this section, we prove Theorem B for $G \not= \mathrm{SL}_2, \mathrm{PGL}_{2}$ and $J$ is hyperspecial. Let $G$ be a split almost simple group over $\mathbb Q_p$, where $p \geq 5$. 

\subsection{Good maximal compact open subgroups and finite quotients}

Let 
\[
\rho: G^{sc} \to G
\]
be the simply connected covering of $G$. In general $\rho(G^{sc}(\mathbb Q_p)) \leq G(\mathbb Q_p)$ is a strict inclusion.

\begin{proposition}[hyperspecial abelianization]
Let $J=G(\mathbb Z_p)$ be a hyperspecial subgroup of $G$ with the reduction map 
\[
r: J \to D=G(\mathbb F_p).
\]
Set $J^\circ=\rho(G^{sc}(\mathbb Z_p))$. Then we have 
$$
[J,J]=J^\circ,  \quad J^{ab}=\pi_1(G) \otimes \mathbb Z_p^\times. 
$$
Moreover, we have $G(\mathbb Q_p)^{ab}= \pi_1(G) \otimes \mathbb Q_p^\times$ and $G(\mathbb F_p)^{ab}=\pi_1(G) \otimes \mathbb F_p^\times$. In particular, 
$J^{ab} \to G^{ab}(\mathbb Q_p)$ is injective.
\end{proposition}
\begin{proof}
Note that $G(\mathbb Z_p)$ is generated by $T(\mathbb Z_p)$ and root subgroups.

The commutator map lifts to $[-,-]: G \times G \to G^{sc}$ and extends to integral models. Therefore, $[J,J] \subseteq J^\circ$. On the other hand, $G^{sc}(\mathbb F_p)$ is perfect when $p \geq 5$. By \cite{vasiu2003surjectivity}, we have $[G^{sc}(\mathbb Z_p), G^{sc}(\mathbb Z_p)]=G^{sc}(\mathbb Z_p)$ hence $J^\circ \subseteq [J,J]$. This shows that $[J,J]=J^\circ$. As each root subgroup lifts along $\rho$, we have $J=T(\mathbb Z_p)J^\circ$ for a maximal torus $T$ of $G$. Hence $J^{ab}=T(\mathbb Z_p) / \rho (T^{sc}(\mathbb Z_p)) = \pi_1(G) \otimes \mathbb Z_p^\times$.

The cases over $\mathbb Q_p$ and $\mathbb F_p$ are proved in the same way.
\end{proof}

\begin{lemma}[hyperspecial lifting lemma] \label{hyper lifting lemma}
Assume that $J=G(\mathbb Z_p)$ is hyperspecial. Let $K \subseteq J$ be a compact open subgroup. If $[D,D] \subseteq r(K)$ then $[J,J] \subseteq K$.
\end{lemma}
\begin{proof}
This follows from \cite{vasiu2003surjectivity} on $G^{sc}$ and above computation of $J^{ab}$.
\end{proof}

\begin{remark}
The result in \cite{vasiu2003surjectivity} is a generalization of a classical result of Serre that if $K \leq \mathrm{SL}_n(\mathbb Z_p)$ is a compact open with $\mathrm{red}(K)=\mathrm{SL}_n(\mathbb F_p)$ then $K=\mathrm{SL}_n(\mathbb Z_p)$.   
\end{remark}

\begin{theorem}
\begin{enumerate}
    \item If $G \not = \mathrm{SO}_{2n+1} (n \geq 1)$, every good maximal compact open is hyperspecial.
    \item If $G=\mathrm{SO}_{2n+1}$ ($n \geq 1$), $K$ is good but non-hyperspecial iff $K$ is the stabilizer of an almost $\pi$-modular lattice. In particular, if $G=\mathrm{SO}_3=\mathrm{PGL}_2$, $K$ is good but non-hyperspecial iff $K$ is the normalizer of an Iwahori $I$. More precisely, $K=I \rtimes \omega$ where $\omega \sim \begin{pmatrix}
        0 & p \\ 1 & 0
    \end{pmatrix}$. 
\end{enumerate}
\end{theorem}
\begin{proof}
This follows from the classification of good maximal compact open subgroups in Bruhat-Tits theory \cite{bruhat1972groupes}.
\end{proof}

\subsection{Hyperspecial rigidity}

\begin{theorem} \label{hyperspecial rigidity rank at least 2}
Let $G$ be a split almost simple group over $\mathbb Q_p$, where $p \geq 5$. Assume that $G \not = \mathrm{SL}_2, \mathrm{PGL}_2$. Then $K \subseteq G(\mathbb Z_p)$ in a hyperspecial is Gelfand iff $\rho(G^{sc}(\mathbb Z_p)) \subseteq K $.
\end{theorem}

\begin{proof}
By assumption on $K$, we have $BK=G$. Hence $K$ acts transitively on $(G/B)(\mathbb Q_p)$ which surjects onto $(G/B)(\mathbb F_p)$. Let $\mathrm{red}(K)=\mathrm{Im}(K \to G(\mathbb F_p))$. By \cite{Seitz1973}, we have $G^{sc}(\mathbb F_p) \subseteq \mathrm{red}{K}$. Hence by Lemma \ref{hyper lifting lemma},  $\rho(G^{sc}(\mathbb Z_p)) \subseteq K$. For the converse direction, we still have Cartan decomposition for $K$ as $J=[J,J]T(\mathbb Z_p)$. Therefore, $\mathcal{H}_K$ is commutative by the standard Gelfand trick.
\end{proof}

\section{Reductions, deep brackets, non-vanishing and good analogs}

In this section, we prove Theorem $B$ and Theorem $C$. 
Our proofs are based on four steps:
\begin{enumerate}
    \item Classify $\mathrm{red}{K}$ as flag transitive and Gelfand subgroups in $D$. For instance, in many cases we have $[D,D] \subseteq \mathrm{red}{K}$.
    \item Flag transitivity will imply $W_1 \not =0$.
    \item Describe $J_i/J_{i+1}$ as a $D$-module and classify $W_i$ as a $\mathrm{red}(K)$-submodule. Once $W_i=J_i/J_{i+1}$, lifting lemma will imply $J_i \subseteq K$ and we are lead to classification of $J_{i} \leq K \leq J$.
    \item If $K$ can have arbitrary deep level, then $G=\mathrm{PGL}_2$. We use $W_1$ and $W_2$ to construct explicit elements in $K \cap J_1$ using fixed by involutions, $M_1$ and show that they generate an elliptic torus in $K$.
\end{enumerate}

Consider a hyperspecial $J=G(\mathbb Z_p)$. Consider the $m$-th congruence subgroup of $J$: 
$$
J_m=\Ker(G(\mathbb Z_p) \to G(\mathbb Z / p^m))
$$ 
and $J_0=J$.
Then we have a natural identification 
$$
J_0/J_1 = G(\mathbb F_p), \quad J_m/J_{m+1} = \mathfrak{g}_{\mathbb F_p}, \forall m \geq 1.
$$

In general, $J_m$ is a non-split extension of $J_{m+1}$ and $J_{m}/J_{m+1}$. Note $p=0 \in \mathfrak{g}_{\mathbb F_p}$, so $J_m^p \subseteq  J_{m+1}, \forall m \geq 1$. Then we have a well-defined $p$-th power map
\[
(-)^p: J_m / J_{m+1} \to J_{m+1} / J_{m+2}.
\]

\begin{definition}[Image up to $m$-th layer]
For a compact open subgroup $K \leq G$, define its image up to $m$-th layer as
$$ 
W_m=Im (K \cap J_m \to J_m/J_{m+1}) = (K \cap J_m) J_{m+1} / J_{m+1} \subseteq \mathfrak{g}_{\mathbb F_p}.
$$
\end{definition}

\begin{theorem}[Deep level lifting] \label{deep level lifting}
We have 
\begin{enumerate}
    \item $W_m \subseteq W_{m+1}$ via $p$-th power and
\[
[W_m, W_n] \subseteq W_{m+n}.
\]
and $W_m = \mathfrak{g}_{\mathbb F_p}$ for large enough $m$.
    \item  $W_m$ is $\mathrm{red}(K)$-stable.
    \item  If $W_m=J_m/J_{m+1}$ for some $m \geq 1$, then $J_{m} \subseteq K$.
\end{enumerate}
\end{theorem}
\begin{proof}
The first claim is Lazard theory, and can be proved using identities
\[
(1+p^mY)^p = 1 + p^{m+1}Y  \mod p^{m+2},
\]
\[
[1+p^m X, 1+p^n Y]=1 + p^{m+n}[X,Y] \mod p^{m+n+1}
\]
under a faithful embedding of $G$ to $GL_n$. See also the computation of the Frattini quotient for a pro-p Iwahori in \cite{cornut2018generators}. The second claim follows from definition. For the last one, by induction we find that $\forall x \in J_m$, $x \in K \mod p^{m+k}$ for every $k \geq 1$. This shows $x \in K$ as $K$ is closed.
\end{proof}

\begin{corollary}
If $W_1 + [W_1, W_1] =\mathfrak{g}_{\mathbb F_p}$, then $J_2 \subseteq K$.
\end{corollary}

\begin{theorem}[Flag transitivity and $W_1$] \label{thm: non-vanishing of W1 using flag hyperspecial}
If $G=BK$, then $W_1 \not =0$.  In particular, if $\mathfrak{g}_{\mathbb F_p}$ is an irreducible $H$-module, then $J_1 \subseteq K$.
\end{theorem}
\begin{proof}
We have a short exact sequence 
\[
1 \to W_1 \to K^{(2)}= K J_2 / J_2 \to H=KJ_1/J_1 \to 1.
\]
As $G=KB$, we see that $K^{(2)}$ acts transitively on $(G/B)(\mathbb Z / p^2)$. We know that 
\[
\# (G/B)(\mathbb Z / p^2)= p^{\dim G/B}  \# (G/B)(\mathbb F_p).
\]
If $W_1=0$, then $p^{\dim G/B} \# (G/B)(\mathbb F_p) | \# H | \# G(\mathbb F_p)$. We see that $v_p(\# H)=v_p(|G(\mathbb F_p)|)$. Hence $H$ contains a Sylow $p$-subgroup of $G(\mathbb F_p)$. Without loss of generality, 
$$
U(\mathbb F_p) \subseteq H.$$ 
We may choose $x \in K$ with reduction to $x_\alpha(1)$ in a root group. Then $x^p = x_\alpha(p) \mod J_2$, $x^p \in J_1 - J_2 $, which is a contradiction to $W_1 =0$. Hence $W_1 \not =0$.   
\end{proof}

\subsection{Hyperspecial $J$ in $\mathrm{PGL}_2=\mathrm{SO}_3$: maximal torus and involution}

Firstly, assume that $J=\mathrm{PGL}_2(\mathbb Z_p)$ is hyperspecial. Recall
\[
[J,J]=J^\circ=\mathrm{Im}(\mathrm{SL}_2(\mathbb Z_p) \to \mathrm{PGL}_2(\mathbb Z_p)).
\]

Every non-split Cartan subgroup of $\mathrm{GL}_2(\mathbb F_p)$ is (up to conjugacy)
\[
\mathbb F_{p^2}^\times \subseteq \mathrm{GL}_2(\mathbb F_p).
\]

\begin{theorem}[Dickson’s classification]
Let $H \leq \mathrm{PGL}_2(\mathbb F_p)$ be a flag transitive subgroup, $p \geq 5$. Then $p+1|\# H$ and one of the following holds.
\begin{enumerate}
    \item $H=\mathrm{PSL}_2(\mathbb F_p)$ or $H=\mathrm{PGL}_2(\mathbb F_p)$.
    \item $H=C_0 \cong C_{p+1}$ is cyclic of order $p+1$ which is the image of a non-split Cartan in $\mathrm{GL}_2(\mathbb F_p)$.
    \item $H=D_{p+1} \subseteq N_0$.
    \item $H=N_0 \cong D_{2(p+1)}$ is the dihedral group of order $2(p+1)$ which is the image of the normalizer of the non-split Cartan.
    \item $H=A_4 (p=5,11), S_4 (p=5,7,11,23), A_5 (p=5,11,19,29,59)$ and $p+1 | \# H$.
\end{enumerate}
\end{theorem}

\begin{theorem}[Flag transitive and Gelfand subgroups of $\mathrm{PGL}_2(\mathbb F_p)$]
Let $H \leq \mathrm{PGL}_2(\mathbb F_p)$ be a flag transitive subgroup, $p \geq 5$. Then $H$ is Gelfand iff
\begin{enumerate}
    \item $H=\mathrm{PSL}_2(\mathbb F_p)$ or $H=\mathrm{PGL}_2(\mathbb F_p)$.
    \item $H=C_0 \cong C_{p+1}$.
    \item $H=N_0 \cong D_{2(p+1)}$.
    \item $H=A_4 (p=5), S_4 (p=5,7,11), A_5 (p=11,19,29)$ and $p+1 | \# H$.
\end{enumerate}
\end{theorem}
\begin{proof}
This can be proved by computing $\dim \rho^{H}$ using  character formula of non-principal irreducible representation $\rho$ of $\PGL_2(\mathbb F_p)$. Note $A_5=\mathrm{PSL}_2(\mathbb F_5)$. We omit the computation.
\end{proof}

\subsubsection{$\mathrm{PSL}_2(\mathbb F_p)\subseteq red(K)$}

Then by Proposition \ref{hyper lifting lemma}, we get $J^\circ \subseteq K \subseteq J$.

\subsubsection{$red(K)=A_4, S_4, A_5$}

Then by Theorem \ref{thm: non-vanishing of W1 using flag hyperspecial}, we get $J_1 \subseteq K \subseteq J$. So $K=red^{-1}(red(K))$. Conversely, for these exceptional levels, we apply Proposition \ref{prop: hyperspecial implies Gelfand} to show that they are Gelfand.

\subsubsection{$red(K)=C_0,N_0$}

We may regard $C_0$ and $N_0$ as subgroups of $J$ via Teichmüller lifting. More precisely, we relate them to unramified elliptic torus.

Let $d \in \mathbb Z_p^\times - (\mathbb Z_p^\times)^2$. We have an embedding 
$$
E=\mathbb Q_p(\sqrt{d}) = \mathbb Q_{p^2} \to \mathrm{Mat}_{2 \times 2}(F)
$$
by sending $\sqrt{d}$ to $A=\begin{pmatrix}
0 & d \\
1 & 0
\end{pmatrix}$. Consider the involution $\theta=A(-)A^{-1}$ on $\mathfrak{sl}_2$.

Then $T=E^\times / F^\times \subseteq J=\PGL_2(\mathbb Z_p)$. Let 
$$
w=\begin{pmatrix}
    1 & 0 \\
    0 & -1
\end{pmatrix} \in J, \quad C_0=\mathbb F_{p^2}^\times / \mathbb F_p^\times \leq T, \quad
N_0= C_0 \rtimes w \leq J.
$$
We know that $T \cong C_0 \times T_1 \cong \mathbb Z / (p+1) \mathbb Z \times \mathbb Z_p$. Here $T_1=T \cap J_1$. Moreover, $(J_1)^{\theta=1}=T \cap J_1 = T_1$.

We have $wAw^{-1}=-A$ and $wcw^{-1}=c^{-1}, \forall c \in C_0$. The adjoint action of $N_0$ on $J_1 / J_2= \mathfrak{sl}_2(\mathbb F_p)$ preserves 
$$
L= \mathfrak{sl}_2(\mathbb F_p)^{\theta=1}= \mathbb F_p.A.
$$
and 
$$
V= \mathfrak{sl}_2(\mathbb F_p)^{\theta=-1}=\{ I + pX | AX=-XA \mod p\}.
$$

Here $\dim V=2, \dim L=1, \dim \mathfrak{sl}_2(\mathbb F_p)=2+1=3.$

\begin{corollary}
If $\mathrm{red}(K)=C_0, N_0$, as a $\mathrm{red}(K)$-module we have 
$$
\mathfrak{sl}_2(\mathbb F_p)= L \oplus V.
$$
Moreover, $[V,V]=L$. And $W_1=\mathrm{Im}(K \cap J_1 \to J_1/J_2)$ is a non-zero submodule of $\mathfrak{sl}_2(\mathbb F_p)$. Hence $W_1=L$ or $W_1=V$ or $W_1=\mathfrak{sl}_2(\mathbb F_p)$.
\end{corollary}
\begin{proof}
Under the trace pairing on $\mathfrak{sl}_2(\mathbb F_p)$, we have the orthogonal decomposition 
$$
\mathfrak{sl}_2(\mathbb F_p)= L \oplus V, \quad V=L^\perp.
$$ 
By Theorem \ref{thm: non-vanishing of W1 using flag hyperspecial}, $W_1 \not =0$. 
\end{proof}

We consider compact open subgroups 
$$
K_{ex}= N_0 U_V \leq K_0 = N_0 J_1 \leq J.
$$
Here $U_V$ is the preimage of $V$ in $J_1$. 

\begin{theorem}
If $K$ is Gelfand and $\mathrm{red}(K)=C_0, N_0$. Then after $J_1$-conjugacy, $T \subseteq K$ or $K=K_{ex}$. 
\end{theorem}
\begin{proof}

By Schur--Zassenhaus theorem on the existence of complements, after conjugacy we may assume that 
$$
C_0 \subseteq \mathrm{red}(K) \subseteq K.
$$

If $W_1=\mathfrak{sl}_2(\mathbb F_p)$, then $J_1 \subseteq K$. Hence $T_1 \subseteq K$, $T=C_0T_1 \subseteq K$.

If $W_1=L$, we get a surjection $K \cap J_1 \rightarrow L$. We hope to show that $T_1=T \cap J_1 \subseteq K$. Then $C_0 \subseteq K$ implies that $T \subseteq K$.

To show this, by surjection we can find 
$$
x \in K \cap J_1, \quad x = 1 + pA \mod p^2 .
$$ 
We consider an average of $x$. Let 
$$
u=x^{-1}\theta(x).
$$
Then $\theta(u)=u^{-1}$ and $u \in K \cap J_2$. As $K \cap J_2$ is pro-$p$ and $p>2$, we have a square root $u^{1/2} \in K \cap J_2$. Let 
$$
y=x u^{1/2}.
$$
Then $$
\theta(y)=y, \quad y \in K \cap J_1, \quad y = 1+ pA \mod p^2.
$$
So $y \in (J_1)^{\theta=1}=T \cap J_1 = T_1$. As $y \not \in J_2$, $y \not \in J_2 \cap T=T_2$. Therefore, $T_1=\left< y \right> \subseteq K$. Hence 
\[
T \subseteq K.
\]

If $W_1=V$, then $W_1 + [W_1,W_1]=\mathfrak{sl}_2(\mathbb F_p)$. By Theorem \ref{deep level lifting} we have 
$$ J_2 \subseteq K.$$ 

Together with $W_1=V$, we find $K \cap J_1=U_V$. Therefore, 
\[
K=\mathrm{red}(K) U_V
\]
We claim that $K'=C_0U_V$ is not Gelfand, which implies that $\mathrm{red}(K) \not = C_0$ and $K=N_0 U_V$.

Let $K'=C_0U_V \leq K_0=N_0J_1$. Note $K_0/K' \cong \mathbb F_p \rtimes \{\pm 1\}$ is non-abelian. But $\mathbb C[K_0/K']$ is a subalgebra of $\mathcal{H}_{K'}$. This shows that $\mathcal{H}_{K'}$ is not commutative. So $K'$ is not Gelfand.
\end{proof}

We show that $K_{ex}$ is Gelfand in Corollary \ref{cor: K_{ex} is Gelfand}. This can also be proved by showing that $K_{ex}gK_{ex}=K_{ex}g^{-1}K_{ex}$.

Combined with Proposition \ref{prop: hyperspecial implies Gelfand}, we know all exceptional examples are Gelfand, and obtain the full classification of Gelfand $K \subseteq J$. 

\subsection{Hyperspecial $J$ in $\mathrm{SL}_2$}

Then $J$ is a hyperspecial and we may assume $J=\mathrm{SL}_2(\mathbb Z_p)$.

\begin{theorem}[Flag transitive and Gelfand subgroups of $\mathrm{SL}_2(\mathbb F_p)$]
Let $H \leq \mathrm{SL}_2(\mathbb F_p)$ be a flag transitive subgroup, $p \geq 5$. Then $H$ is Gelfand iff
\begin{enumerate}
    \item $H=\mathrm{SL}_2(\mathbb F_p)$.
    \item $H=2.A_4 (p=5), 2.S_4 (p=7), 2.A_5 (p=11,19,29)$ and $p+1 | \# H$.
\end{enumerate}
\end{theorem}
\begin{proof}
We have $p+1 | \# H$ by flag transitivity. So $\# H$ even, hence $H$ contains an order $2$ element, which must be $-I$, so $Z(\mathrm{SL}_2(\mathbb F_p)) \subseteq H$. We apply classification in $\mathrm{PGL}_2(\mathbb F_p)$ and character table of $\mathrm{SL}_2(\mathbb F_p)$.
\end{proof}

\begin{theorem}
If $G=\mathrm{SL}_2(\mathbb Q_p)$, $K$ is Gelfand iff 
\begin{enumerate}
    \item $J$ is hyperspecial, $K=J$.
    \item $p \leq 29$, $K=\mathrm{red}^{-1}(H)$ where $H=2.A_4 (p=5)$, $H=2.S_4 (p=7)$, $H=2.A_5 (p=11,19,29)$.
\end{enumerate}
\end{theorem}
\begin{proof}
We use Theorem \ref{thm: non-vanishing of W1 using flag hyperspecial} to find that $J_1 \subseteq K \subseteq J$. Therefore, we show $K$ must be one of these groups.
Conversely, for these exceptional groups, direct computations show they are Gelfand.
\end{proof}

\subsection{Good non-special $J$ in $\mathrm{SO}_{2n+1}$: a similar filtration}

Now consider $G=\mathrm{SO}_{2n+1}$ and $J=\mathrm{Stab}(\Lambda)$ for a quadratic lattice $\Lambda= W \oplus  \mathbb Z_pe$, where $(e,e)=p$ and $W$ is a standard hyperbolic unimodular lattice of rank $2n$.

\begin{definition}[Filtration on $J$] \label{defn: filtration on non-special J}
Consider the surjective reduction map
\[
r: J \to D=O(\Lambda / p\Lambda^\vee ) \cong O_{2n}(\mathbb F_p).
\]
Define 
\[
R=\Ker(J \to D), \quad P_m=\Ker(J \to \mathrm{Stab}(\Lambda/p^m\Lambda))= O(\Lambda) \cap (1 + p^m End(\Lambda)), \forall m \geq 1.
\]
\end{definition}

\begin{proposition}[Good abelianization]
$$
[J,J]=J \cap \rho(G^{sc}(\mathbb Q_p)), \quad J^{ab}=D^{ab} = C_2 \times C_2.
$$
\end{proposition}
\begin{proof}
The proof is via elementary computation of matrices and is left to the reader.
\end{proof}

\begin{proposition}[Good quotient mod $p^2$] \label{Good quotient R/P} We have
$$
R/P = \mathbb F_p^{2n}, \quad J/P=\mathbb F_p^{2n} \rtimes D.
$$
where the group $D$ acts on $\mathbb F_p^{2n}$ by $std \otimes \det$.
\end{proposition}
\begin{proof}
This follows from direct computations of matrices.
\end{proof}

We note that $R$ is a pro-$p$ group, which allows us to define a similar filtration on $R$ using exponentials. Consider 
\[
\log P \subseteq \log R \subseteq \mathfrak{so}(\Lambda).
\]
By computation we find that 
$$
\log P = p \mathfrak{so}(\Lambda) + p X, \log R= p \mathfrak{so}(\Lambda) + X, 
$$
where $X=\begin{pmatrix}
    0 & -pv \\
    v^{t} Q & 0  
\end{pmatrix}, v \in \mathbb Z_p^{2n}.$

Let $$
J_{2m+1}=\exp(p^{m+1} \mathfrak{so}(\Lambda)  + p^m X), J_{2m+2}=\exp(p^{m+1} \mathfrak{so}(\Lambda)  + p^{m+1} X), 
$$

\begin{lemma}[Good filtration]
We have 
\[
[J_i,J_j] \subseteq J_{i+j},  (-)^p: J_i/J_{i+1} \cong J_{i+2} / J_{i+3}.
\]
And $J_1/J_2=R/P=\mathbb F_p^{2n}$, $J_2/J_3=\mathfrak{so}_{2n}(\mathbb F_p)$.
\end{lemma}
\begin{proof}
This follows from direct computation.
\end{proof}

\begin{remark}
We may relate the filtration on $J$ to the Moy--Prasad filtration for the non-special vertex fixed by $J$. The filtration induces a $\mathbb Z/2$-graded Lie algebra structure on 
\[
\mathfrak{so}_{2n+1}=\mathfrak{so}_{2n} \oplus \mathbb F_p^{2n}.
\]
Moreover, it may be used to compute the Frattini quotient of $R$ as in \cite{cornut2018generators}. For any lattice chain $L_{i+1} \subseteq L_i \subseteq L_{i-1} \subseteq ...$, we may study $K=\Stab(L_i)$ using a filtration $K_m=\{A | AL_{i} \subseteq L_{i+m}\}$. In the case of classical groups, for parahoric $K$,  this filtration will recover Moy--Prasad filtration by \cite{lemaire2009comparison} up to renormalization.

For instance, consider a vertex quadratic lattice $pL^\vee \subseteq L \subseteq L^\vee$ which corresponds to a vertex $x$ and a maximal compact open $J(L)=\Stab(L)$ for $G=SO(V)$. Let $U=L/pL^\vee$ and $W=L^\vee/L$, which gives a $J(L)$-stable short exact sequence
\[
0 \to U \to L^\vee / pL^\vee \to W \to 0.
\]
we have a reduction map 
\[
\mathrm{red}: J \to D \leq O(U) \times O(W)
\]
where $D=\{ (u,w) \in O(U) \times O(W) | \det u \det w=1 \}$ and the maximal parahoric is 
\[
J^\circ = \mathrm{red}^{-1} (SO(U) \times SO(W))
\]

We now assume $U \not =0, W \not =0$. Then $[J:J^\circ]=2$. Consider 
$$
R=\Ker(\mathrm{red}) \leq J, \quad P = \Ker (R \to \mathrm{Hom}(U,W)=U \otimes W).
$$
Then for the Moy-Prasad filtration of $G$ at $x$, we have $G_{x,1/2}$ and $P=G_{x,1}$ by \cite{lemaire2009comparison}. We may compute
that 
\[
G_{x,m+1/2} / G_{x,m+1}= U \otimes W, \quad G_{x,m}/ G_{x,m+1/2}= \mathfrak{so}(U) \oplus \mathfrak{so}(W)
\]
and deduce that 
\[
R^{ab}=R/P=R/\Phi(R)=U \otimes W.
\]
We may study the natural action of $D$ on $R/P=U \otimes W$, which gives a proof of Proposition \ref{Good quotient R/P} and explains the determinant twist.
\end{remark}

For any compact open subgroup $K \subseteq J$, the image 
$$
M_1=\mathrm{Im} (K \cap R \to  R/P)
$$ 
is a $\mathrm{red}(K)$-stable subspace of $\mathbb F_p^{2n}$.

\begin{theorem}[Good deep level lifting for $SO_{2n+1}, n \geq 2$] \label{thm: good deep level}
If $P(K \cap R)=R$, then $K \cap R=R$. In other words, $R \subseteq K$. 
\end{theorem}
\begin{proof}
 From above filtration, similar to the hyperspecial case, we deduce 
\[
\Phi(R)=P.
\] 
\end{proof}

\begin{lemma}[Good non-vanishing] \label{lemma:good non-vanishing}
If $K$ is Gelfand, then $K \cap R \not \subseteq P$. In other words, $M_1 \not =0$. 
\end{lemma}
\begin{proof}
Consider the group 
\[
\Gamma=KP/P \leq V \rtimes H \leq V \rtimes D.
\]
We have a short exact sequence
\[
1 \to M_1 \to \Gamma \to H \to 1.
\]

Choose a standard maximal isotropic subspace $Y \subseteq V$ and $B_D$ be the stabilizer of a standard isotropic flag $0 \subseteq Y_1 \subseteq ... \subseteq Y_n=Y$. Then 
\[
(B \cap J)P / P = Y \rtimes B_D.
\]
From $G=BK$, we deduce that the mod $p^2$ transitivity
\[
V \rtimes D = ( Y \rtimes B_D ) \Gamma.
\]
In particular, $\#(V \rtimes D) | \#(Y \rtimes B_D) \# M_1 \# H$. As 
$p \nmid [D:B_D]$, similar to the hyperspecial case we have
\[
\dim_{\mathbb F_p} M + v_p(\#H) \geq n.
\]

If $n=1$, then $H \leq D=\mathrm{O}_2(\mathbb F_p)$ and $v_p(\#H)=0$. Hence $M_1 \not =0$.

Now assume $n \geq 2$. Assume that $M_1=0$. Then $\Gamma=\{ (f(h), h) \}$ is the graph of a map $f: H \to V$. We have 
\[
(v,g)(w,h)=(v+gw,gh).
\]
As $\Gamma$ is a subgroup, we find 
\[
f(gh)=f(g)+gf(h), \forall g,h \in H.
\]
So $f: H \to V$ is a $H$-cocycle. If the $1$-cocycle is trivial, then $f(v)=v_0-v_0h$ for some $v_0 \in V$. Then $\Gamma=(v_0,1)H(v_0,1)^{-1}$. After conjugacy, we may assume that $\Gamma = H \leq D$. Then we get 
\[
(Y \rtimes B_D) \Gamma= (Y \rtimes B_D) H = Y \times D
\]
which is not $V \rtimes D$, a contradiction to mod $p^2$ transitivity. Hence $M_1 \not =0$.

We now show that the cohomology group $H^1(H,V)=0, \forall n \geq 2$. If $n \geq 3$, then $[D,D] \subseteq H$ and we are done by direct computations. Now assume that $n=2$. Then we are done by $-I \in H$ from Theorem \ref{Thm: flag and Gelfand in O_4}.
\end{proof}

\begin{proposition} \label{lifting lemma [D,D]}
Let $K \subseteq J$ be a compact open subgroup of $G$.  If $[D,D] \subseteq \mathrm{red}{K}$, $G=BK$ and $n \geq 2$, then 
$$
[J,J] \subseteq K.
$$ 
\end{proposition} 
\begin{proof}
By assumption, $R/P$ is an irreducible $[D,D]$-module. Hence $M_1 =0$ or $M_1=R/P$. Theorem \ref{thm: good deep level} and Lemma \ref{lemma:good non-vanishing} gives $R \subseteq K$, so $K=\mathrm{red}^{-1}(\mathrm{red}{K})$. Hence $[J,J] =\mathrm{red}^{-1}([D,D]) \subseteq K$.
\end{proof}

\begin{theorem}
Let $n \geq 3$. A compact open subgroup $K \leq G$ is a Gelfand level iff $[J,J] \subseteq K \subseteq J$ for a good maximal compact open $J$ and $G=BK$.    
\end{theorem}
\begin{proof}

Assume $K \subseteq J=\Stab(\Lambda)$ where $\Lambda$ is almost $\pi$-modular. As $\mathcal{H}_K$ is commutative, we always have $G=BK$. Similar to the hyperspecial case, by lifting flags we see that 
$$
\mathrm{red}{K} \subseteq D=O_{2n}(\mathbb F_p)
$$
is flag transitive. And $\mathrm{red}{K}$ is also a Gelfand subgroup by Theorem \ref{thm: flag transitive + Gelfand mod p}.

If $n \geq 3$, by classification in \cite{Seitz1973}, we obtain that $[D,D] \subseteq \mathrm{red}{K}$. From lifting in Proposition \ref{lifting lemma [D,D]}, we get $[J,J] \subseteq K$. 

The other direction follows from that if $K$ is normal and $G=BK$, then by the Gelfand trick and the Cartan decomposition (which holds for good $J$), $\mathcal{H}_K$ is commutative.
\end{proof}

We have $J^{ab}=D^{ab}=C_2 \times C_2$. If $K$ is flag transitive, then $\det: K \to D^{ab} \to \{\pm 1\}$ must be surjective. Therefore, there are $3$ classes of Gelfand $K \subseteq J$.

And $J^{ab}_{hyp}=C_2$, so we see that there are exactly $2 + 3= 5$ classes of Gelfand $K$ in $G(\mathbb Q_p)$, up to conjugacy.

\subsection{Good non-special $J$ in $\mathrm{PGL}_2=\mathrm{SO}_3$: ramified maximal torus and involution}

We apply Definition \ref{defn: filtration on non-special J} for $n=1$. Consider 
$$
J= I \rtimes \begin{pmatrix}
    0 & 1 \\
    p & 0
\end{pmatrix} = \begin{pmatrix}
    a & b \\ pc & 1
\end{pmatrix} \cup \begin{pmatrix}
    pb & a \\ p & pc
\end{pmatrix}.
$$
Similarly, we compute the filtration firstly. Consider the reduction map
$$
r: J \to D=O_2(\mathbb F_p)=\mathbb F_p^\times \rtimes w, \quad \begin{pmatrix}
    a & b \\ pc & 1
\end{pmatrix} w^i \mapsto aw^i \mod p.
 $$
Then 
$$
R=\mathrm{Ker}(r)=I^+= \begin{pmatrix}
    1+p\mathbb Z_p & b \\ pc & 1
\end{pmatrix} .
$$
The natural map 
\[
\phi: R \to \mathbb F_p^2, \quad  \begin{pmatrix}
    a & b \\ pc & 1
\end{pmatrix}  \mapsto (b, c) \mod p
\]
Then by \cite{cornut2018generators}
$$
P:=\Ker(\phi)= \begin{pmatrix}
    1+ p \mathbb Z_p & p \mathbb Z_p \\ p^2 \mathbb Z_p & 1
\end{pmatrix} = [R,R]=\Phi(R).
$$ 

For $t \in \mathbb F_p^\times$ consider its Teichmüller lift $[t] \in \mathbb Z_p^\times$. Let 
\[
d_t= \begin{pmatrix}
    [t] & 0  \\ 0 & 1
\end{pmatrix}, \quad s_t= \begin{pmatrix}
    0 & [t]  \\ p & 0
\end{pmatrix}.
\]
Then $\widetilde{D}=\left<d_t,s_t\right> \leq J$ is a lifting of $D=O_2(\mathbb F_p)$. The action of $\widetilde{D}$ on $\mathbb F_p^2$ is given by 
\[
d_t (x, y)=(tx, t^{-1}y), \quad s_t (x,y)=(t y, t^{-1}x).
\]

Hence we have 
$$
J/P= \mathbb F_p^2 \rtimes D,  \quad J=R \rtimes \widetilde{D}.
$$

For any compact open $K$, let 
$$
H=\mathrm{red}(K) \leq D, \quad M_1=Im(K \cap R \to R/P).
$$

Then $M_1$ is a $H$-submodule of $R/P=\mathbb F_p^2$. 

Note that $s_t= \begin{pmatrix}
    0 & [t]  \\ p & 0
\end{pmatrix} \in J$ is a reflection in $G$. Consider the involution $\theta_t=s_t(-)s_t^{-1}$ on $R/P$. We have 
$$
(R/P)^{s_t=1} = \{ (x,y) | x=ty, y=t^{-1}x \} = \mathbb F_p.(t,1)
$$
is $1$-dimensional. 

Consider the ramified torus 
\[
T_t= \mathbb Q_p(\sqrt{p[t]})^\times / \mathbb Q_p^\times \subseteq J.
\]
We note that 
\[
T_t=T_t^1 \times \left< s_t \right  >.
\]
Here
\[
T_t^1=R \cap T_t = \begin{pmatrix}
    1 & [t]c \\
    p c & 1
\end{pmatrix} \subseteq R.
\]
And $\phi(T_t^1)=\mathbb F_p.(t,1)$.

We now classify $K$ according to the structure of $H$ and $M_1$. Note that $H \leq D$ is a Gelfand and flag transitive subgroup.

\begin{theorem}
If $J$ is good non-special, then $K \subseteq J$ is Gelfand iff $T' \subseteq K$ for a ramified maximal torus $T' \subseteq G$.
\end{theorem}
\begin{proof}
One direction is clear by Saito--Tunnell theorem. 

For another direction, assume $K$ is Gelfand. Then $G=BK$. We know that $M_1 \not =0$ by Lemma \ref{lemma:good non-vanishing}. 

Either $M_1=\mathbb F_p^2$ or $M_1$ is a line. If $M_1=R/P$, then $R \subseteq K$ as $\Phi(R)=P$. Then $K=r^{-1}(H)$. There must be some $s_t \in H \subseteq K$, which implies that $T_t \subseteq K$.

Assume that $M_1$ is a $H$-stable line. Then 
\[
M= \mathbb F_p.(t,1)
\]
for some $t$. The stabilizer of $\mathbb F_p.(t,1) $ in $\widetilde{D}$ is 
\[
\mathrm{Stab}((t,1))=  \{ 1, d_{-1}, s_{-t}, s_t \}.
\]
We claim that $s_t \in H$. Otherwise, $H=\left<s_{-t} \right>$. Then the image of $K$ in $J/P$ is $\overline{K} = \mathbb F_p.(t,1)  \rtimes H  $. Consider $\Delta= \mathbb F_p^2 \rtimes \left< s_{-t}, d_{-1} \right>$, then $\overline{K}$ is a normal subgroup of $\Delta$. Hence the group algebra $\mathbb C[\Delta/\overline{K}]$ is a subalgebra of $\mathcal{H}_K$ by zero extension. But $\Delta/\overline{K}=\mathbb F_p \rtimes \pm 1$ is not abelian, a contradiction. 

Now $s_t \in H$. We claim that we also have $\phi(T_t^1)=(R/P)^{s_t} \leq K$, hence $T_t \subseteq K$ as required.  Pick $x \in K \cap R$ with non-zero image $x \mod P \in M$. In other words, 
$$
x \mod P \in M=(R/P)^{s_t=1} = \{ (x,y) | x=ty, y=t^{-1}x \} = \mathbb F_p.(t,1)
$$

We use a similar average argument as in the hyperspecial case. Let 
\[
u=x^{-1}\theta_t(x), \quad y=xu^{1/2} \in K \cap R.
\]
Then $\theta_t(y)=y$ and $y \mod P \not =0 \in M_1 $, hence $y \in T_t^1 \leq \mathbb Z_p$ is a topological generator. This implies that $T_t^1 \subseteq K$.

\end{proof}

\subsection{Good non-special $J$ in $\mathrm {SO}_5$: Gelfand and flag transitivity}

Assume that $J$ is good non-special. Recall 
$$
R/P=\mathbb F_p^4, \quad J/P=\mathbb F_p^4 \rtimes D.
$$

Let $X=\mathrm{PGL}_2(\mathbb F_p)$ with determinant map $\eta: X \to \{ \pm 1\}=C_2$ and $S=\mathrm{PSL}_2(\mathbb F_p)=\Ker \eta$. We consider the projection
\[
p: D=O_4(\mathbb F_p) \to \overline{D}= PO_4(\mathbb F_p)
\]
where $\Ker p=\{ \pm I \}$. We have natural identification
\[
PO_4(\mathbb F_p) = (X \times_{\eta} X) \rtimes \left< \tau \right>.
\]
where $\tau$ acts by switching two factors of $X$. So $\tau^2=1$. And
$$
PSO_4(\mathbb F_p)=X \times_{\eta} X.
$$

The group $D$ acts on the flag variety 
$$
D/B_D = (\mathbb P^1(\mathbb F_p) \times \mathbb P^1(\mathbb F_p)) \times \{+,-\}
$$ 
which is a disjoint union of two copies of $\mathbb P^1(\mathbb F_p) \times \mathbb P^1(\mathbb F_p)$. The action of $\pm I$ is trivial, and $\tau$ acts by permutation on $\{+, -\}$.

Let $H \leq D$ be a subgroup. Set 
$$
H_0=p(H) \cap PSO_4(\mathbb F_p), \quad A=A_H=\textrm{proj}_1(H_0) \leq X, \quad C=C_H=A_H \cap S.
$$

\begin{lemma}
Asume that $\overline{H}$ is flag transitive on $D/B_D$. Then up to conjugacy, we have 
\[
H_0= A \times_{Q} A
\]
where $A \to Q \overset{\eta}\to \{ \pm 1 \} $ is a finite quotient. Moreover, $H_0$ is flag transitive on $\mathbb P^1(\mathbb F_p) \times \mathbb P^1(\mathbb F_p)$ and $C_H$ is flag transitive on $\mathbb P^1(\mathbb F_p)$. 
\end{lemma}
\begin{proof}
As $p(H)$ permutes $\{\pm\}$, we have $(a,b)\tau \in p(H)$ for some $(a,b)$. Hence $pr_1(H_0) \cong pr_2(H_0) \cong A$. By Goursat Lemma, we have $H_0=A \times_Q A$.

By flag transitivity, $H_0=p(H) \cap PSO_4(\mathbb F_p)$ acts transitively on $\mathbb P^1(\mathbb F_p) \times \mathbb P^1(\mathbb F_p)$. So $A$ is flag transitive on $\mathbb P^1(\mathbb F_p)$.

We claim that $C$ is also flag transitive. Otherwise from $[A:C] \leq 2$ we see that $C$ has two orbits $\Omega_1, \Omega_2 \subseteq \mathbb P^1(\mathbb F_p)$ and $A - C$ switches $\Omega_1$ and $\Omega_2$. But for $(a,b) \in H_0$ we have $\eta(a)=\eta(b)$. Therefore, $H_0$ preserves $\Omega_1 \times \Omega_1 \bigcup \Omega_2 \times \Omega_2$, which contradicts to the flag transitivity of $H_0$. In conclusion, $C$ is flag transitive. 
\end{proof}

\begin{lemma}
If $H$ is Gelfand and flag transitive in $D$, then $C$ is Gelfand in $S$. 
\end{lemma}
\begin{proof}
Otherwise, there is an irreducible representation $\rho$ of $S$ such that $\dim \rho^{C} \geq 2$. Pick $v_1, v_2 \in \rho^{C}$ that are linearly independent.

Then $U=V \otimes V$ is an irreducible representation of $E=(S \times S) \rtimes \tau$ where $\tau$ acts by switching two factors. Note that $E \leq \overline{D}$ has index $2$. We have 
$$
v_1 \otimes v_2 + v_2 \otimes v_1, v_1 \otimes v_1, v_2 \otimes v_2 \in U^{p(H) \cap E}, 
$$
Hence $\dim U^{p(H) \cap E} \geq 3$. Then the induction of $U$ to $\overline{D}$ is a direct sum of at most two irreducible representation of $\overline{D}$. As $p(H)$ is Gelfand, we must have $\dim U^{p(H) \cap E} \leq 1 + 1=2$. Contradication!
\end{proof}

Note $C$ is flag transitive implies that $(p+1) | \# C$. By Dickson's classification, we have 

\begin{proposition}
A subgroup $C \leq S=\mathrm{PSL}_2(\mathbb F_p)$ is flag transitive and Gelfand iff 
\begin{enumerate}
    \item $C=\mathrm{PSL}_2(\mathbb F_p)$.
    \item or $p=5$, $C=A_4$ is of order $12$.
    \item or $p=7$, $C=S_4$ is of order $24$.
    \item or $p=11,19,29$, $C=A_5$ is of order $60$.
\end{enumerate}

\end{proposition}

\begin{theorem}[Flag transitive and Gelfand subgroups of $O_4(\mathbb F_p)$] \label{Thm: flag and Gelfand in O_4}
A subgroup $H$ is flag transitive and Gelfand iff up to conjugacy, 
\begin{enumerate}
    \item $[O_4(\mathbb F_p), O_4(\mathbb F_p)] \subseteq H$ and $\det H = \pm 1$.
    \item $p=5$, $p(H) = (A_4 \times A_4) \rtimes C_2$, $p(H) = (S_4 \times_{C_2} S_4) \rtimes C_2$.
    \item $p=7$, $p(H) = (S_4 \times S_4) \rtimes C_2$.
    \item $p=11,19,29$, $p(H) = (A_5 \times A_5) \rtimes C_2$.
\end{enumerate}
Moreover, $\pm I \in H$.
\end{theorem}
\begin{proof}
For all these $H$ we can check $HgH=Hg^{-1}H$ hence $H$ is Gelfand.

On the other hand, assume that $H$ is flag transitive and Gelfand, then we have a classification of $C$ by previous proposition. We claim that $-I \in H$. Pick an order $2$ element $t \in C$ and lift to $T \in \mathrm{SL}_2(\mathbb F_p)$. We must have $T^2 = - I$. Let $N= \{ t \in A | (t,1) \in H_0 \}$. Then $N \leq C$ and $N \trianglelefteq A$. We have $H_0=AN$ so flag transitivity implies $N$ is nontrivial. Hence $N$ must contain a order $2$ element $t$. Then there is a $x \in H$ such that $p(x)=(t,1)$. Looking at such $x \in O_4(\mathbb F_p)$ we find that $x^2=-I \in H$.

We also claim that $\tau \in p(H)$ up to conjugacy. This is because $p(H)$ switches $\{ \pm \}$ so $(a,b)\tau \in p(H)$. Up to conjugacy, we may assume that $(a,a^{-1})\tau \in p(H)$.

Assume that $C=PSL_2(\mathbb F_p)$. Then we get $[O_4(\mathbb F_p),O_4(\mathbb F_p)] \subseteq H$. This will imply flag transitivity once we have $\det H = \pm 1$

Assume that $C$ is exceptional. Note that $A=C$ or $[A:C]=2$ so we may also classify $A$. As $H_0=A \times_Q A$ and $(p+1)^2 | \# H_0 = \frac{(\# A)^2}{\# Q}$, we conclude that $Q=1$ unless $p=5$ and $C=A_4$ and $A=S_4$. 

By classification, $p(H)$ must be of the form in the list.
\end{proof}

\begin{proposition}
If $K$ is Gelfand, we must have $R \subseteq K$ and $K=\mathrm{red}^{-1}(\mathrm{red}(K))$.
\end{proposition}
\begin{proof}
By above classification, $R/P$ is always irreducible as a $H$-module and $-I \in H$.

We know that $M_1 \not =0$ by Lemma \ref{lemma:good non-vanishing}. As $M_1 \not =0$, by irreducibility we get $M_1=R/P$ so $R \subseteq K$. Hence $K=\mathrm{red}^{-1}(\mathrm{red}(K))$.

Hence we conclude similarly to the case $n \geq 3$.
\end{proof}

\begin{theorem}
If $G=\mathrm{SO}_5(\mathbb Q_p)$, $K \subseteq J$ is Gelfand iff
\begin{itemize}
    \item $J$ hyperspecial, $[J, J] \subseteq K \subseteq J$.
    \item $J$ non-hyperspecial, $[J,J] \subseteq K \subseteq J$ and $G=BK$.
    \item $J$ non-hyperspecial, $p \leq 29$, $K=\mathrm{red}^{-1}(H)$ where $H \leq O_4(\mathbb F_p)$ is a Gelfand and flag transitive subgroup.
\end{itemize}\end{theorem}

In particular, $G=\mathrm{SO}_5$ has weak Gelfand rigidity.
\begin{proof}
We apply above proposition. The only missing ingredient is to show that these $K=\mathrm{red}^{-1}(H)$ for $p \leq 29$ are indeed Gelfand subgroups, where $H$ is exceptional. But for these $K$, direct computation shows that $KgK=Kg^{-1}K$. Hence $K$ is Gelfand by the standard Gelfand trick.
\end{proof}

\section{Iwahori classification and index sets}

If a compact open subgroup contains an Iwahori, then it is a union of Iwahori double cosets. A natural question is which unions of Iwahori double cosets are subgroups of $G$. In this subsection, we give a complete answer and use it to prove Theorem D.

Let $G$ be a reductive group defined over a local field $F$. Let $S$ be a maximal $F$-split torus of $G$. Let $M=Z_G(S)$ be the minimal $F$-Levi of $G$. Let $N=N_G(S)$ and $M_1$ be the unique parahoric subgroup of $M(F)$. The Iwahori--Weyl group
$$
\widetilde{W}=N(F)/M_1
$$ has a natural projection to the relative finite Weyl group $W_0= N(F) / M(F)$, with kernel $\Lambda_M=M(F)/M_1$.

Let $I$ be the Iwahori corresponding to an alcove $\mathfrak{a}$ in the apartment $\mathcal{A}$ of $S$. Let $W_{aff}$ be the affine Weyl group generated by affine reflections $S_{\mathrm{aff}}$  of walls of $\mathfrak{a}$. Then 
\[
\widetilde{W} = W_{\mathrm{\mathrm{aff}}} \rtimes \Omega
\]
where $\Omega$ is the (abelian) subgroup of length zero elements. If $G$ is simply connected, then $\Omega=1$. We have the Iwahori decomposition
\[
G(F) = \bigcup_{w \in \widetilde{W}} I \dot{w} I.
\]
where $\dot{w} \in N(F)$ is a lift of $w$.

\begin{theorem}
Let $R \subseteq \widetilde{W}$ be a subset. Then the union $\bigcup_{w \in R} I \dot{w} I$ is a compact open subgroup of $G$ iff $R \leq \widetilde{W}$ is a subgroup of the form
\[
R= W_S \rtimes A
\]
where 
\begin{itemize}
    \item $W_S \leq W_{\mathrm{aff}}$ is generated by a subset $S \subseteq S_{\mathrm{aff}}$.
    \item $A \leq \Omega$ is a subgroup.
    \item $W_S$ is finite, $A$ is finite and stabilizes $S$.
\end{itemize} 
\end{theorem}
\begin{proof}
One direction is clear. For another direction, it is classical and follows from \cite{bruhat1972groupes} using Iwahori--Matsumoto relation. More precisely, if a reduced word $w=s_1 \dots s_d \in R$ then any index in the support of $T_wT_{w^{-1}}$ must also be in $R$. So $s_i \in R$ and $W_S$ is generated by simple reflections.
\end{proof}

\begin{theorem}
$K=K_R$ is Gelfand iff
\[
pr(W_S \rtimes A)= W_0.
\]
In particular, if $A=1$ then $K$ is a special parahoric.
\end{theorem}
\begin{proof}
If $K$ is a parahoric ($A=1$), then this follows from the main theorem of \cite{lansky2002parahoric}. In general, the argument of \cite{lansky2002parahoric} applies.
\end{proof}

\section{Generalized Satake isomorphisms}

In this subsection, we generalize the Satake isomorphisms for good maximal compact open subgroups \cite{bruhat1972groupes}. 

Let $G$ be a split reductive group over $\mathbb Q_p$, $p \geq 5$. Let $K$ be a Gelfand level. Define 
\[
T_K=\mathrm{proj}(K \cap B \to T) \leq T. 
\]

The Satake transform gives a homomorphism of commutative algebras

\[
\mathcal{S}_K: \mathcal{H}_K \rightarrow \mathbb C[T(\mathbb Q_p)/T_K]^W .
\]

\begin{theorem}[Generalized Satake isomorphisms]
Let $K$ be a Gelfand subgroup of $G$. 
\begin{enumerate}
    \item The subgroup $T_K$ is $W$-stable. And $\mathcal{S}_K$ is surjective.
    \item $f \in \Ker (\mathcal{S}_K)$ iff $\pi(f)=0$ for any irreducible quotient $\pi$ of principal series on $T$.
    \item For general $K$, we have 
    \[
    \mathcal{H}_K \cong \mathbb C[T(\mathbb Q_p)/T_K]^W \times \prod_{s} \mathcal{O}(X_s)
    \]
    where $X_s$ is the Bernstein variety of non-principal component $s$ such that there is an irreducible $\pi \in s$ with $K$-fixed vector.
\end{enumerate}
 \end{theorem}
 \begin{proof}

For any character $\chi: T(\mathbb Q_p) \to \mathbb C^\times$, the normalized principal series $I(\chi)=i_B^G \chi$ has non-zero $K$-invariant vector iff $\chi|_{T_K}=1$. Let $X_K=\{ \chi: T(\mathbb Q_p) \to \mathbb C^\times | \chi|_{T_K}=1 \}$. As $I(\chi)$ and $I(w \circ \chi)$ has same semisimplification for any $w \in W$ and taking $K$-invariant is an exact functor, we see that $X_K$ is $W$-stable hence $T_K$ is $W$-stable. So $X_K/W$ is a union of connected component of the Bernstein variety $X_G$ of $G$, and 
\[
\mathcal{O}(X_K / W) =\mathbb C[T(\mathbb Q_p)/T_K]^{W}.
\]
The Bernstein center of $G$ is 
\[
\mathfrak{Z}_G=\mathcal{O}(X_G) = \prod_{s} \mathcal{O} (X_s)
\]
the product of coordinate rings of all Bernstein components. The restriction map 
\[
r: \mathfrak{Z}_G \to \mathcal{O}(X_K / W)  
\]
is naturally surjective. For the natural map $i: \mathfrak{Z}_G \to Z(\mathcal{H}_K), \quad z \to z *e_K$, we have 
\[
\mathcal{S}_K \circ i(f) = r(f).
\]
This shows that $\mathcal{S}_K$ is always surjective.
 
For the second claim, by the definition of the Satake homomorphism, the kernel of $\mathcal{S}_K$ is exactly the set of $f \in \mathcal{H}_K$ that vanish on irreducible quotients of principal series.

For the last claim, we apply \cite[Proposition 3.14]{bernstein1984centre} which shows that the center of a Hecke algebra can be computed as coordinate rings of Bernstein components. See also \cite{boumasmoud2026center}. So the first claim is a corollary of the last claim.

 \end{proof}

In particular, if $K$ contains a Iwahori, then $\mathcal{H}_K \cong \mathbb C[T(\mathbb Q_p)/T_K]^W$.

\begin{theorem}[Satake isomorphism for normal $K$]
Let $p \geq 5$. For a Gelfand $K$ in a maximal compact open $J$ such that $[J,J] \subseteq K \subseteq J$, then $\Ker(\mathcal{S}_K)=0$.
\end{theorem}
\begin{proof}
We claim that $J^{ab} \to G(\mathbb Q_p)^{ab}$ is injective. The claim is true for both hyperspecial and good maximal compact open by our computations.

Then $\pi ^K \not =0$ implies $(\pi \otimes \chi)^{J} \not =0$ for a $1$-dimensional character $\chi$ of $G(\mathbb Q_p)$. Therefore, $\pi$ is a subquotient of principal series. 
\end{proof}

We also can compute each $\mathcal{H}_K$ in our classification explicitly using representation theory.

\subsection{Irreducible representations of $G=\mathrm{PGL}_2(\mathbb Q_p)$ with $K_{ex}$-fixed vectors}

Recall
$$
K_{ex}= N_0 U_V \leq K_0 = N_0 J_1 \leq J.
$$
Here $U_V$ is the preimage of $V$ in $J_1$.  

Note that $K_0$ is of $J$-level $0$ so every supercuspidal with $K_0$-fixed vector is of depth zero.  We find 
$$
\mathrm{c-Ind}_{K_0}^{G} 1 = \mathrm{c-Ind}_{J}^G (\mathrm{Ind}^{\mathrm{PGL}_2}_{N_0} 1).
$$

\begin{proposition}
$$
\mathcal{H}_{K_0} \cong \mathbb C[\mathbb Z \oplus \mathbb F_p^\times /\{ \pm 1 \}]^{\sigma} \oplus \mathbb C^{\lfloor \frac{p+1}{4} \rfloor}.
$$
where $\sigma(n,u)=(-n,u^{-1})$. In particular,
\[
\mathcal{H}_{K_0} \cong \mathbb C[u]^{s} \times \mathbb C[z,z^{-1}]^{r} \times \mathbb C^{\lfloor \frac{p+1}{4} \rfloor}
\]
where $2r+s=\frac{p-1}{2}$ and $s=2$ if $p=1 \mod 4$ or $s=1$ if $p = 3 \mod 4$.
\end{proposition}
\begin{proof}
As $K_0$ contains the unramified elliptic torus, $K_0$ is Gelfand.
From  \cite[Section 4-5]{mercuri2020modular}, using the character table of $\mathrm {PGL}_2(\mathbb F_p)$ we have ($c$ is the unique order $2$ element in $C_0$ and $\theta$ is a character of $C_0$)
$$
(\mathrm{Ind}^{\mathrm{PGL}_2}_{N_0} 1)= 1 \oplus \bigoplus_{\chi^2 \not =1 , \chi \sim \chi^{-1}, \chi(-1)=1 } \sigma_\chi \oplus \bigoplus_{\theta^2 \not =1, \theta(c)=-1, \theta \sim \theta^{-1}} \rho_\theta \oplus \rho_{p=1 \mod 4}
$$
as a representation of $PGL_2(\mathbb F_p)$. Here $ \rho_{p=1 \mod 4}=0$ if $p=3 \mod 4$ and $ \rho_{p=1 \mod 4}= St \otimes \eta$ if $p= 1 \mod 4$. From this, we obtain the explicit isomorphism.
\end{proof}

We fix a non-trivial character $\psi$ of $\mathbb F_p$ and define $\Lambda_a(c(1+pX))=\psi(Tr(aAX))$ as a character of $C_0J_1$.

\begin{proposition}
$$
\mathrm{Ind}_{K_{ex}}^{K_0} 1 = 1 \oplus \bigoplus_{a \in \mathbb F_p^\times /<\pm 1>} \mathrm{Ind}_{C_0 J_1}^{K_0} \Lambda_a.
$$
\end{proposition}
\begin{proof}
$C_0U_V$ is normal in $K_0$ and 
\[
K_0 / C_0 U_V = \mathbb F_p \rtimes C_2.
\]
And 
$Im (K_{ex} \to K_0 / C_0U_V)= C_2$. Therefore,  $\mathrm{c-Ind}_{K_{ex}}^{K_0} 1$ is the permutation representation of $\mathbb F_p \rtimes C_2$ on $\mathbb F_p$. We obtain the decomposition.
\end{proof}

Then 
$$
 \pi_a= \mathrm{c-Ind}_{C_0J_1}^G \Lambda_a
$$ is an irreducible supercuspidal representation of positive depth with $\dim \pi_a^{K_{ex}}=1$. The irreducibility of $\pi_a$ can be proved by computing intertwining elements \cite[Lemma 3.2.3]{fintzenaws}. Hence we may deduce that
\[
\mathrm{c-Ind}_{K_{ex}}^G 1 \cong \mathrm{c-Ind}_{K_0}^G 1 \oplus\bigoplus_{a \in \mathbb F_p^\times / <\pm 1>} \pi_a.
\]

\begin{corollary} \label{cor: K_{ex} is Gelfand}
There is an isomorphism of $\mathbb C$-algebras
$$
\mathcal{H}_{K_{ex}} \cong \mathcal{H}_{K_0} \times \mathbb C^{\frac{p-1}{2}}.
$$
In particular, $K=K_{ex}$ is also Gelfand.
\end{corollary}

\begin{remark}
It seems that these positive depth supercuspidals have a geometric realization via Deligne--Lusztig varieties of deep levels.
\end{remark}

\bibliographystyle{alpha}
\bibliography{reference}

\end{document}

%% file: macros-zhiyu.tex
\usepackage{amsthm} 
\theoremstyle{plain}
\newtheorem*{theoremA}{Theorem A}
\newtheorem*{theoremB}{Theorem B}
\newtheorem*{theoremC}{Theorem C}
\newtheorem*{theoremD}{Theorem D}

\newtheorem{proposition}{Proposition}[section]

\newtheorem{corollary}[proposition]{Corollary}
\newtheorem{lemma}[proposition]{Lemma}
\newtheorem{theorem}[proposition]{Theorem}
\newtheorem{remark}[proposition]{Remark}
\newtheorem{example}[proposition]{Example}

\newtheorem{definition}[proposition]{Definition}

\usepackage{amsmath} 
\usepackage{amssymb} 
\usepackage{amsthm}
\usepackage{amsfonts}            
\usepackage{mathrsfs}
\usepackage[all]{xy}
\usepackage{mathtools}
\usepackage{mathabx}
\usepackage{colonequals}
\usepackage{tikz} 
\usepackage{microtype}

\usepackage{cite}
\usepackage{comment} 
\usepackage[pagebackref]{hyperref} 
\hypersetup{  
	colorlinks=true,
	linkcolor=red!50!black,,
	citecolor=green,
	urlcolor=magenta,
}

\usepackage{dynkin-diagrams}
\def\row#1/#2!{#1_{\IfStrEq{#2}{}{n}{#2}} & \dynkin{#1}{#2}\\}

\usepackage{xcolor}

\newcommand{\PGL}{\mathrm {PGL}}

\newcommand{\Ker}{\mathrm {Ker}}

\newcommand{\Stab}{\mathrm {Stab}}